\documentclass[12pt,reqno]{amsart}
\usepackage[utf8]{inputenc}

\usepackage{amsmath}\allowdisplaybreaks
\numberwithin{equation}{section}
\usepackage{amssymb}
\usepackage{amsfonts}
\usepackage{amsthm}
\usepackage{mathrsfs}
\usepackage{cases}
\usepackage{siunitx}
\usepackage{subcaption}
\usepackage{float}
\usepackage{placeins}

\usepackage{array}
\usepackage{booktabs}
\usepackage{longtable}
\usepackage{multirow}
\usepackage{makecell}
\usepackage{tabularx}
\usepackage{nicematrix}

\usepackage{tikz}\usetikzlibrary{tikzmark, arrows.meta}
\usepackage{xcolor}
\usepackage{graphicx}

\usepackage[linesnumbered, ruled, vlined]{algorithm2e}
\DontPrintSemicolon
\SetKwInput{KwRequire}{Input:}
\SetKwInput{KwEnsure}{Output:} 

\usepackage[colorlinks=true, linkcolor=blue, citecolor=blue, urlcolor=blue]{hyperref}
\usepackage[nameinlink]{cleveref}

\usepackage[left=2cm, right=2cm, top=2cm, bottom=2cm]{geometry}

\usepackage[normalem]{ulem}

\makeatletter
\newcommand\figcaption{\def\@captype{figure}\caption}
\newcommand\tabcaption{\def\@captype{table}\caption}
\renewcommand\subsection{\@startsection{subsection}{2}%
  \z@{.5\linespacing\@plus.7\linespacing}{.3\linespacing}%
  {\normalfont\bfseries}}
\makeatother

\DeclareMathOperator{\Ima}{Im}
\newcommand{\R}{\mathbb{R}}
\newcommand{\exhead}{%
  \par\addvspace{.6\linespacing plus .7\linespacing}%
  \refstepcounter{subsection}%
  \noindent{\normalfont\bfseries Example~\thesubsection.}\hspace{0.5em}%
}

\begin{document}
\emergencystretch=2em

\title[SF-ELM for Poisson Problems with Corner Singularities]
      {Singularity-frozen extreme learning machine using auxiliary mapping technique for solving Poisson equation with corner singularities}
	\author[Y. Huang, X. Xiong, N. Yi, Y. Zhang]{Yiting Huang$^\dagger$, Xiong Xiong$^{\ddagger}$, Nianyu Yi$^{\S,*}$, and Yidan Zhang$^{\P}$}
	
	\address{$^\dagger$ School of Mathematics and Computational Science, Xiangtan University, Xiangtan 411105, P.R. China}
	\email{huangyitingnn@163.com}
	
	\address{$^\ddagger$ School of Mathematics and Statistics, Northwestern Polytechnical University, Xi’an, 710072, P.R. China} \email{xiongxiongnwpu@mail.nwpu.edu.cn}
	
	\address{$^\S$ National Center for Applied Mathematics in Hunan, Hunan Key Laboratory for Computation and Simulation in Science and Engineering; School of Mathematics and Computational Science, Xiangtan University, Xiangtan 411105, P.R. China}
	\email{yinianyu@xtu.edu.cn}
	\thanks{$^*$Corresponding author.}
	
	\address{$^\P$ School of Mathematics and Data Science, Shaanxi University of Science and Technology, Xi’an, 710021, P.R. China}
	\email{yidanzhang@sust.edu.cn}


\begin{abstract}
Physics-informed extreme learning machine (PIELM) faces significant challenges in solving partial differential equations with corner singularities, whose solutions exhibit unbounded gradients and low regularity near re-entrant corners and crack tips. In this paper, we propose the singularity-frozen extreme learning machine (SF-ELM), a meshless framework inspired by the auxiliary mapping technique, for Poisson equations with corner singularities. SF-ELM freezes, prior to computation, both an angle-dependent auxiliary mapping and the randomly assigned hidden-layer parameters, and composes the hidden-layer basis functions with the mapping. On domains with several corners, the coordinate mappings are centered at each singular vertex, and the outputs of the corresponding sub-networks are summed linearly to form the approximate solution.
Compared with existing neural-network-based methods, SF-ELM offers three key advantages: (i) it builds the network architecture on a tailored coordinate transformation and embeds the singularity factors of the solution exactly in advance, which yields an efficient extreme learning machine approximation for singular problems; (ii) it requires only the opening angle of the domain geometry and no prior knowledge of the explicit singular functions; and (iii) it introduces no additional trainable parameters, retaining the non-iterative structure of PIELM.
We validate SF-ELM on a series of two-dimensional examples covering re-entrant corners, cracks, multi-corner polygonal domains and a semilinear equation. Numerical results show that, compared with the standard PIELM and the singularity-enriched physics-informed neural network (SEPINN), SF-ELM substantially improves the approximation accuracy for problems with corner singularities and maintains consistently high accuracy across the geometries considered.
\end{abstract}


\maketitle

\section{Introduction}
\label{sec:intro}

The idea of solving partial differential equations with neural networks dates back to the 1990s \cite{CalabroFabianiSiettos2021}. In recent years, with the development of theory and computing power, such methods have received increasing attention in scientific computing. Compared with the finite element method (FEM), neural network methods require no mesh and are flexible on complex geometries. However, their training usually requires iterative optimization, which is expensive, and their convergence theory is still incomplete. The extreme learning machine (ELM) \cite{HuangZhuSiew2006} offers a way to reduce training cost: it randomly fixes the input weights and biases of a single hidden layer and determines only the output weights. The physics-informed extreme learning machine (PIELM) \cite{DwivediSrinivasan2020} applies this idea to partial differential equations and requires no iterative training for linear equations. Related methods include the local extreme learning machine (locELM) \cite{DongLi2021LocELM}, the random feature method (RFM) \cite{ChenChiEYang2022RFM}, transferable neural networks (TransNet) \cite{ZhangBaoJuZhang2024TransNet}, adaptive-growth randomized neural networks (AG-RaNN) \cite{DangWang2024AGRNN}, and the deep collocation method \cite{WengMaoShen2026DCM}. PIELM has also been used for the bifurcation analysis of nonlinear problems \cite{FabianiCalabroRussoSiettos2021} and for high-dimensional problems \cite{WangDong2024ELMHD}. For smooth solutions, these methods usually reach high accuracy at low cost. 

For the imposition of boundary conditions, the extreme theory of functional connections (X-TFC) \cite{Schiassi2021XTFC} satisfies initial and boundary conditions analytically through constrained expressions, and the least-squares ELM with equality constraints (LSE-ELM) \cite{DeFalco2026LSEELM} extends this to domains of general shape. For weak-form discretizations, randomized neural networks have been combined with the Petrov--Galerkin method (RNN-PG) \cite{Shang2023RNNPG} and with the discontinuous Galerkin method (LRNN-DG) \cite{Sun2024LRNNDG}. For precision and stability, the variable projection method (VarPro) \cite{DongYang2022VarPro} optimizes the hidden-layer parameters, overlapping Schwarz preconditioners \cite{Shang2025SchwarzRaNN} accelerate the solution of linear systems, and rank-inspired neural networks (RINN) \cite{Peng2026RINN} reduce sensitivity to random initialization by orthogonalizing preprocessing.

In this paper, we focus on Poisson problems with corner singularities. When a polygonal domain has a re-entrant corner or a crack, the exact solution is singular at the corner \cite{BabuskaOh1990MAM}. Even if the right-hand side is smooth, the solution behaves singularly near the corner, and this behavior degrades the accuracy of the finite element method on the whole domain \cite{CaiKimKimKong2006}.
Such solutions admit a singular-function representation, that is, a linear combination of singular functions plus a regular part  \cite{Kondratiev1967,Grisvard1985,Dauge1988}. Within the finite element framework, the standard remedies for corner singularities include mesh refinement \cite{BabuskaKelloggPitkaranta1979, BabuskaGuo1986}, the singular function method (SFM) \cite{FixGulatiWakoff1973}, the dual singular function method (DSFM) \cite{BlumDobrowolski1982,CaiKim2001}, and the Fourier singular complement method (FSCM) \cite{CiarletJungKaddouriLabrunieZou2005}. 
All of them rely on a mesh, and SFM and DSFM in addition require explicit expressions for the singular functions. New strategies that are computationally efficient and that handle corner singularities effectively are therefore needed.

Despite the remarkable success of neural networks in many fields, solving corner singular problems with them remains a major challenge. The approximation accuracy of deep neural networks depends on the regularity of the solution, and for solutions with corner singularities such methods may perform poorly or fail altogether  \cite{HuJinZhou2024SEPINN}. The activation functions in common use are smooth, and so is the resulting approximating function, which is one reason why neural networks struggle to approximate non-smooth solutions \cite{ZhuLiZhang2025XPIELM}. PIELM faces the same difficulty: its hidden-layer parameters are fixed, and the corresponding approximation space is spanned by fixed smooth functions. 
A similar phenomenon is classical in approximation theory. For the uniform approximation of the absolute value function, the error of best polynomial approximation is of the order of the reciprocal of the degree \cite{Bernstein1914}, whereas Newman \cite{Newman1964} proved that rational approximations converge root-exponentially. As noted by Gopal and Trefethen \cite{GopalTrefethen2019}, the key to Newman's construction is that the poles are clustered exponentially near the singular point. 
When PIELM was applied to Poisson crack problems, the error was much larger than for smooth problems, with a pronounced error near the crack tip \cite{ZhuLiZhang2025XPIELM}. To address these issues, the singularity-enriched physics-informed neural network (SEPINN) \cite{HuJinZhou2024SEPINN} and the extended PIELM (XPIELM) \cite{ZhuLiZhang2025XPIELM} have recently been proposed. SEPINN adds singular functions to the approximation space. Similarly, the extended Galerkin neural network (xGNN) \cite{AinsworthDong2025XGNN} adds functions describing the singular behavior to the Galerkin neural network \cite{AinsworthDong2021GNN}. For problems with singular sources such as point or line sources, the singularity-splitting deep Ritz method (SSDRM) \cite{HuJinZhou2023SSDRM} separates the singular part analytically by means of the fundamental solution. These methods can capture the singularity, but they require prior knowledge of the singular form of the solution and iterative training, which is expensive. XPIELM multiplies networks with fixed hidden layers by singular factors and requires no iterative training. It is highly accurate on crack problems, but its factors are derived for the crack tip.

To solve singular Poisson problems more effectively, we adopt the auxiliary mapping technique developed by Babu\v{s}ka and Oh \cite{BabuskaOh1990MAM,LucasOh1993MAM,OhBabuska1995MAM}: 
the input coordinates of ELM are transformed by the auxiliary mapping from the physical coordinate system to another coordinate system, which is tailored to the corner singularity, then the Laplacian of the neural network approximation is calculated exactly, and the output weights are obtained from the linear least-squares method. 
We design the network architecture on the basis of a tailored coordinate transformation, embedding the singularity factors of the solution exactly and a priori into the network, so as to achieve an efficient extreme learning machine approximation for singular problems.
The mapping depends only on the opening angle and, like the input weights and biases, is fixed prior to computation rather than trained. 
We call the proposed method the singularity-frozen extreme learning machine (SF-ELM). 
Numerical experiments show that the proposed SF-ELM solves singular Poisson problems effectively.

The rest of the paper is organized as follows. Section~\ref{sec:prelim} collects the preliminaries, including the corner singularity problem, the auxiliary mapping technique, and the physics-informed extreme learning machine. 
Section~\ref{sec:method} proposes SF-ELM and extends it to domains with several singular corners. Section~\ref{sec:numerics} demonstrates the effectiveness of the proposed method in a series of numerical examples, and Section~\ref{sec:conclusions} concludes the paper.

\section{Preliminaries}
\label{sec:prelim}

This section states the Poisson equation with corner singularities and gives an overview of the auxiliary mapping technique and the physics-informed extreme learning machine.

\subsection{Corner singularity problem}\label{sec:problem}
Let $\Omega\subset\R^2$ be a bounded open polygonal domain with boundary $\partial\Omega$. The domain may contain a crack, on whose two faces boundary conditions are prescribed separately (the computational domains used in this paper are shown in Fig.~\ref{fig:domains}). Given a source term $f\in L^2(\Omega)$ and a boundary function $g$, we consider the Poisson boundary value problem
\begin{equation}
  \label{eq:poisson}
  \left\{
  \begin{aligned}
    -\Delta u &= f && \text{in }\Omega,\\
    u &= g && \text{on }\partial\Omega.
  \end{aligned}
  \right.
\end{equation}
Owing to the presence of re-entrant corners or cracks, even when the source term $f$ and the boundary function $g$ are sufficiently smooth, the exact solution $u$ generally exhibits corner singularities near the vertices or crack tips \cite{BabuskaOh1990MAM,HuJinZhou2024SEPINN} and can be written as a linear combination of singular functions and a regular part \cite{Kondratiev1967,Grisvard1985,Dauge1988}. The presence of singularities in the solution severely degrades the approximation accuracy of standard numerical methods, including neural network solvers \cite{HuJinZhou2024SEPINN}. Specifically, the approximation accuracy of neural networks depends critically on the Sobolev regularity of the exact solution, and for low-regularity solutions with corner or crack singularities, standard methods often suffer a marked loss of accuracy or fail altogether \cite{HuJinZhou2024SEPINN}.
Moreover, the activation functions in common use (other than ReLU) are smooth, so the resulting approximating functions, including those of PIELM with fixed hidden-layer parameters, are also smooth and struggle to capture non-smooth singular behavior, which produces large errors near corners or crack tips \cite{ZhuLiZhang2025XPIELM}. Solving such problems accurately and efficiently therefore requires methods designed specifically for corner singularities.

\subsection{Auxiliary mapping technique}\label{sec:auxmap}
Consider the case in which $\Omega$ has a single re-entrant vertex located at the origin with opening angle $\omega\in(\pi,2\pi)$, set $\lambda=\pi/\omega\in(1/2,1)$ and take $0<\theta<\omega$ in a neighborhood of this vertex. Let $2\le p<\infty$ and $q=p/(p-1)$ be the conjugate exponent of $p$ (i.e., $1/p+1/q=1$). Suppose that the source term $f\in W^k_p(\Omega)$, the boundary function $g$ belongs to the trace space $W^{k+2-1/p}_p(\Gamma_j)$ on each edge $\Gamma_j$ of the polygon and is continuous at every vertex, and $(k+2/q)/\lambda$ is not an integer. Then the exact solution $u$ of \eqref{eq:poisson} admits the following decomposition near the vertex \cite{Grisvard1985}:
\begin{equation}
  \label{eq:expansion}
  u = w + \sum_{0<m\lambda<k+2/q} K_m\,\mathfrak{S}_m, \qquad w\in W^{k+2}_p(\Omega),
\end{equation}
where $w$ is the regular part of the solution, the sum runs over all positive integers $m$ satisfying $0<m\lambda<k+2/q$, $K_m\in\R$ are constants, and $\mathfrak{S}_m$ is defined by
\begin{equation}
  \label{eq:Sm}
  \mathfrak{S}_m(r,\theta) =
  \begin{cases}
    r^{m\lambda}\sin(m\lambda\theta)\,\chi(r,\theta), & m\lambda\notin\mathbb{Z},\\
    r^{m\lambda}\bigl\{\ln r\,\sin(m\lambda\theta)+\theta\cos(m\lambda\theta)\bigr\}\,\chi(r,\theta), & m\lambda\in\mathbb{Z}.
  \end{cases}
\end{equation}
Here $\chi$ is a smooth cutoff function associated with the vertex. It equals $1$ in a neighborhood of the vertex and its support does not intersect the closures of the edges other than the two edges meeting at this vertex. The same decomposition holds at a crack tip ($\omega=2\pi$, $\lambda=1/2$) \cite{Grisvard1985}: 
\[\mathfrak{S}_m=\left\{\begin{aligned}
r^{m/2}\sin(m\theta/2)\,\chi,&\qquad m\ {\rm\ is\ odd},\\
r^{m/2}\{\ln r\,\sin(m\theta/2)+\theta\cos(m\theta/2)\}\,\chi,&\qquad m\ {\rm\ is\ even}.\end{aligned}\right.\]
For positive integers $m$, we denote $S_m(r,\theta)=r^{m\lambda}\sin(m\lambda\theta)$, so that $\mathfrak{S}_m=S_m$ in the neighborhood of the vertex where $\chi\equiv 1$ whenever $m\lambda\notin\mathbb{Z}$.

Within the finite element framework, Babu\v{s}ka and Oh \cite{BabuskaOh1990MAM} and Lucas and Oh \cite{LucasOh1993MAM} proposed the auxiliary mapping technique.
Specifically, let $z=x_1+\mathrm{i}x_2=r e^{\mathrm{i}\theta}$ be the complex coordinate in the physical plane ($z$-plane), and take a sectorial neighborhood $\Omega_{R_0}=\{(r,\theta):0<r<R_0,\ 0<\theta<\omega\}\subset\Omega$ of radius $R_0>0$ around the origin. Introduce an auxiliary complex plane ($\zeta$-plane) with complex coordinate $\zeta=\xi+\mathrm{i}\eta=\rho e^{\mathrm{i}\phi}$, where $(\xi,\eta)$ are the Cartesian coordinates and $\rho=|\zeta|=\sqrt{\xi^2+\eta^2}\ge 0$ and $\phi=\arg\zeta$ are the radial and angular polar coordinates in the $\zeta$-plane (satisfying $\xi=\rho\cos\phi$ and $\eta=\rho\sin\phi$). On the half-disk sector $\widehat\Omega_{R_0}=\{(\rho,\phi):0<\rho<R_0^{\lambda},\ 0<\phi<\pi\}$ in the $\zeta$-plane, define the conformal mapping $\varphi:\widehat\Omega_{R_0}\to\Omega_{R_0}$ \cite{BabuskaOh1990MAM,LucasOh1993MAM} by
\begin{equation}
  \label{eq:mapphi}
  z=\varphi(\zeta)=\zeta^{1/\lambda}=\rho^{1/\lambda}e^{\mathrm{i}\phi/\lambda},
\end{equation}
whose polar form is $r=\rho^{1/\lambda}$ and $\theta=\phi/\lambda$ (i.e., $x_1=\rho^{1/\lambda}\cos(\phi/\lambda)$ and $x_2=\rho^{1/\lambda}\sin(\phi/\lambda)$). The mapping $\varphi$ maps the half-disk sector $\widehat\Omega_{R_0}$ of opening angle $\pi$ in the $\zeta$-plane bijectively onto the sector $\Omega_{R_0}$ of opening angle $\omega$ in the $z$-plane. Substituting $r=\rho^{1/\lambda}$ and $\theta=\phi/\lambda$ into $S_m(r,\theta)=r^{m\lambda}\sin(m\lambda\theta)$ and denoting the composite function by $\hat S_m=S_m\circ\varphi$, we obtain
\begin{equation}
  \label{eq:Smzeta}
  \hat S_m(\rho,\phi)=(S_m\circ\varphi)(\rho,\phi)=\bigl(\rho^{1/\lambda}\bigr)^{m\lambda}\sin\!\left(m\lambda\cdot\frac{\phi}{\lambda}\right)=\rho^{m}\sin(m\phi)=\Ima\zeta^{m}.
\end{equation}
Since $\Ima\zeta^{m}=\Ima(\xi+\mathrm{i}\eta)^{m}$ is a homogeneous harmonic polynomial of degree $m$ in $(\xi,\eta)$ for every positive integer $m$, each $S_m$ composed with $\varphi$ becomes a polynomial in the $\zeta$-plane.

Furthermore, the inverse mapping $\psi=\varphi^{-1}:\Omega_{R_0}\to\widehat\Omega_{R_0}$ is given by $\zeta=\psi(z)=z^{\lambda}$, which maps the sector $\Omega_{R_0}$ in the $z$-plane onto the half-disk sector $\widehat\Omega_{R_0}$ in the $\zeta$-plane, with polar form $\rho=r^{\lambda}$ and $\phi=\lambda\theta$, or in component form,
\begin{equation}
  \label{eq:map}
  \xi=r^{\lambda}\cos(\lambda\theta),\qquad \eta=r^{\lambda}\sin(\lambda\theta).
\end{equation}

\subsection{Physics-informed extreme learning machine}\label{sec:background}
An extreme learning machine (ELM) \cite{HuangZhuSiew2006} is a single-hidden-layer feedforward neural network. With $n$ hidden-layer neurons and a linear activation in the output layer, the network output is given by
\begin{equation}
  \label{eq:G}
  G(x;\boldsymbol{\alpha},\boldsymbol{\beta},\mathbf{w}) = \sum_{i=1}^{n} w_i\,\sigma(\alpha_i\cdot x + \beta_i),
\end{equation}
where $\sigma$ is the activation function, $\alpha_i\in\R^2$ and $\beta_i\in\R$ are the input weight and bias of the $i$th hidden-layer neuron, $w_i\in\R$ is the output weight, and we write $\boldsymbol{\alpha}=(\alpha_1,\dots,\alpha_n)$, $\boldsymbol{\beta}=(\beta_1,\dots,\beta_n)$, and $\mathbf{w}=(w_1,\dots,w_n)$. In the ELM, $\boldsymbol{\alpha}$ and $\boldsymbol{\beta}$ are randomly generated and kept fixed, so that only the output weights $\mathbf{w}$ need to be determined \cite{CalabroFabianiSiettos2021}.

PIELM \cite{DwivediSrinivasan2020} applies ELM to solve partial differential equations. Writing $\sigma_i(x)=\sigma(\alpha_i\cdot x+\beta_i)$, the approximate solution of problem \eqref{eq:poisson} is expressed as
\begin{equation}
  \label{eq:elm}
  \tilde u(x;\mathbf{w}) = \sum_{i=1}^{n} w_i\,\sigma_i(x).
\end{equation}
Substituting $\tilde u$ into \eqref{eq:poisson} and enforcing the equation and boundary condition at $M$ interior collocation points $x_j\in\Omega$ and $M_b$ boundary collocation points $y_k\in\partial\Omega$ leads to a linear system for $\mathbf{w}$:
\begin{equation}
  \label{eq:system}
  \begin{bmatrix} \mathbb{S} \\ \mathbb{B} \end{bmatrix} \mathbf{w}
  = \begin{bmatrix} \mathbf{f} \\ \mathbf{g} \end{bmatrix},
\end{equation}
where 
\[\begin{aligned}\mathbb{S}_{ji}=-\Delta\sigma_i(x_j)/\sqrt{M},&\qquad \mathbb{B}_{ki}=\tau\,\sigma_i(y_k)/\sqrt{M_b},\\
\mathbf{f}_j=f(x_j)/\sqrt{M},&\qquad \mathbf{g}_k=\tau g(y_k)/\sqrt{M_b},\end{aligned}\]
and $\tau>0$ is a boundary weight. When $M+M_b>n$, the system \eqref{eq:system} is overdetermined, and its least-squares solution is taken as the output weight vector $\mathbf{w}$, with no iterative training.

PIELM has achieved great success for problems with smooth solutions \cite{DongLi2021LocELM,ChenChiEYang2022RFM,WangDong2024ELMHD}. However, for problems with corner singularities, PIELM still struggles to obtain high-accuracy numerical solutions \cite{ZhuLiZhang2025XPIELM}. 
In the following, we analyze, through an illustrative example, why PIELM fails on corner singular problems. 
Write $x=(x_1,x_2)\in\R^2$, and let $(r,\theta)$ be polar coordinates centered at the origin, that is, $x_1=r\cos\theta$ and $x_2=r\sin\theta$ with $\theta\in[0,2\pi)$. For an opening angle $\omega\in[\pi,2\pi]$, let $\lambda=\pi/\omega$ and consider the Laplace equation on $\Omega_\omega=\{x\in(-1,1)^2:0<\theta<\omega\}$:
\begin{equation}
  \label{eq:failure}
  \left\{
  \begin{aligned}
    -\Delta u &= 0 && \text{in }\Omega_\omega,\\
    u &= g && \text{on }\partial\Omega_\omega,
  \end{aligned}
  \right.
\end{equation}
whose exact solution is $u=S_1=r^{\lambda}\sin(\lambda\theta)$, with the boundary function $g$ given by the exact solution. When $\omega=\pi$, $\lambda=1$ and $\Omega_\omega$ is the rectangle $(-1,1)\times(0,1)$, so the exact solution $u=r\sin\theta=x_2$ is smooth; $\omega=3\pi/2$ and $\omega=2\pi$ correspond to the L-shaped domain and the cracked domain with a slit along the positive $x_1$-axis, respectively. Whenever $\omega>\pi$, $u$ has a corner singularity at the origin.

We solve problem \eqref{eq:failure} using PIELM for $\omega\in\{\pi,5\pi/4,3\pi/2,7\pi/4,2\pi\}$. The input weights and biases are sampled uniformly at random from $[-3,3]^2$ and $[-3,3]$, respectively, and the boundary weight is $\tau=10$. The training set consists of $3000$ interior and $800$ boundary collocation points, excluding interior points within a distance $10^{-4}$ of the origin; the test set consists of $10^4$ interior points. We test $n=50,100,200,400,800,1600$ neurons with $5$ random seeds for each setting and report the median relative $\ell_2$ error.

\begin{figure}[!htb]
  \centering
  \includegraphics[width=0.8\textwidth]{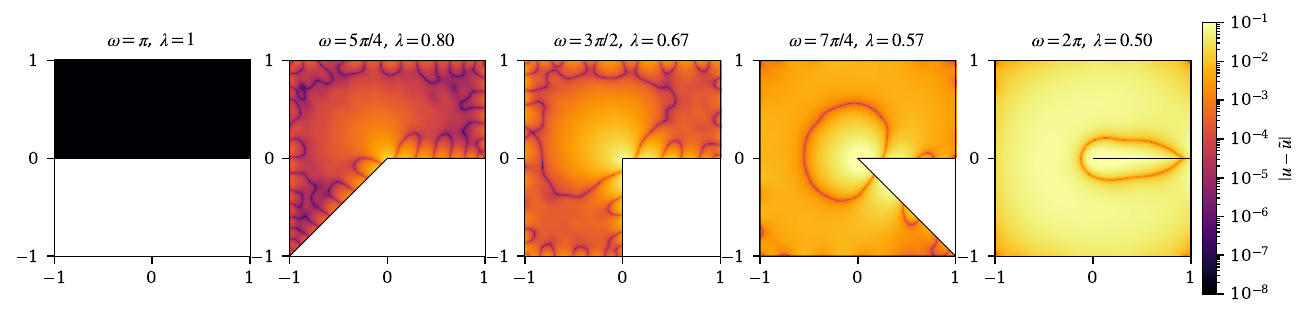}
  \caption{Pointwise error $|u-\tilde u|$ of PIELM for problem \eqref{eq:failure} ($n=400$, logarithmic color scale).}
  \label{fig:failure_error}
\end{figure}

\begin{figure}[!htb]
  \centering
  \includegraphics[width=0.85\textwidth]{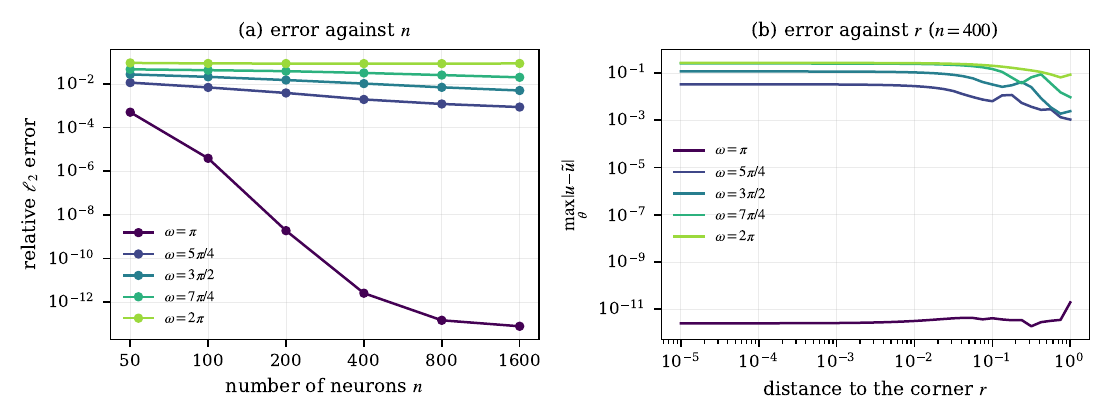}
  \caption{Errors of PIELM for problem \eqref{eq:failure}: (a) median relative $\ell_2$ error over $5$ random seeds against the number of neurons $n$; (b) $\max_\theta|u-\tilde u|$ at $n=400$ against the distance $r$ to the corner.}
  \label{fig:failure_conv}
\end{figure}

Fig.~\ref{fig:failure_error} shows the pointwise error distributions at $n=400$. For $\omega=\pi$, the error is below $10^{-10}$ throughout the domain; as $\omega$ increases, the error rises overall and attains its maximum near the corner. Fig.~\ref{fig:failure_conv}(a) displays the error against the number of neurons. For $\omega=\pi$, the relative $\ell_2$ error decays rapidly with $n$, reaching $2.6\times10^{-12}$ at $n=400$. For $\omega>\pi$, the error decreases very slowly: as $n$ increases from $50$ to $1600$, the error drops only from $2.7\times10^{-2}$ to $5.0\times10^{-3}$ for $\omega=3\pi/2$, and stays around $8.5\times10^{-2}$ almost independently of $n$ for $\omega=2\pi$. Fig.~\ref{fig:failure_conv}(b) shows that, for $\omega=5\pi/4,3\pi/2,7\pi/4$, the error near the corner is about $30$--$50$ times that at $r=1$. 
These results confirm that PIELM approximates smooth solutions accurately, whereas for corner singular solutions increasing the number of neurons does not effectively improve the accuracy, and the failure becomes more pronounced as the opening angle increases.

\begin{figure}[!htb]
  \centering
  \includegraphics[width=0.75\textwidth]{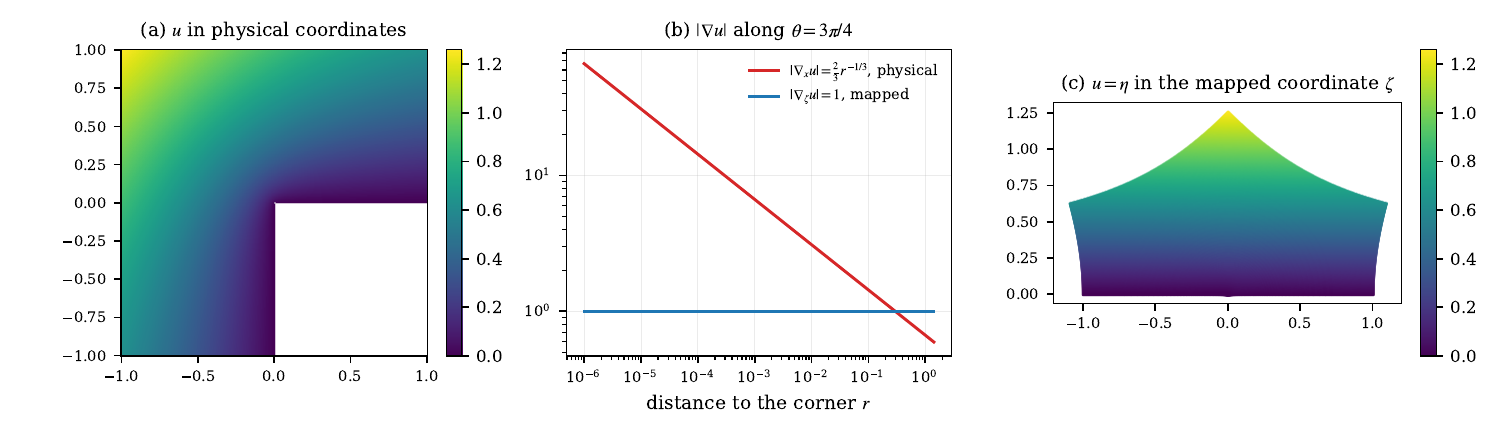}
  \caption{Comparison of the exact solution $u=S_1=r^{2/3}\sin(2\theta/3)$ on the L-shaped domain ($\omega=3\pi/2$, $\lambda=2/3$) in the physical and mapped coordinates: (a) solution in the physical coordinates; (b) gradient magnitude along the ray $\theta=3\pi/4$ against the distance $r$ to the corner (log--log scale), where the red line is $|\nabla_x u|=\tfrac{2}{3}r^{-1/3}$ in the physical coordinates and the blue line is $|\nabla_\zeta u|\equiv1$ in the mapped coordinates; (c) solution $u=\eta$ in the mapped coordinates $\zeta$.}
  \label{fig:mapping}
\end{figure}

The failure of PIELM stems from the unbounded gradient of the solution near the corner. A direct calculation gives $|\nabla u|=\lambda r^{\lambda-1}$. When $\omega>\pi$, we have $\lambda<1$, so $|\nabla u|$ blows up as $r\to0$, and the more so the larger $\omega$ is. Fig.~\ref{fig:mapping}(a)(b) illustrates the case $\omega=3\pi/2$: along the ray $\theta=3\pi/4$, $|\nabla_x u|$ grows like $r^{-1/3}$ as $r\to0$. By contrast, the approximation space of PIELM is spanned by fixed smooth functions $\sigma(\alpha_i\cdot x+\beta_i)$, each having a bounded gradient near the corner, and can therefore approximate the solution only at a degraded convergence rate, failing to reach high accuracy \cite{ZhuLiZhang2025XPIELM}.

On the other hand, if the mapped coordinates $\zeta=(\xi,\eta)$ of \eqref{eq:map} are taken as the independent variables, then \eqref{eq:Smzeta} gives $S_1\circ\varphi=\Ima\zeta=\eta$, i.e., the solution reduces to a linear function of $\zeta$ with $|\nabla_\zeta u|\equiv1$ (Fig.~\ref{fig:mapping}(b)(c)). This has the same form as the smooth solution $u=x_2$ for $\omega=\pi$, which PIELM resolves to high accuracy. Motivated by this observation, the next section uses the mapped coordinates as the input of PIELM to propose the SF-ELM method.

\FloatBarrier
\section{Singularity-frozen extreme learning machine for Poisson problems with corner singularities}\label{sec:method}
In this section, we combine the auxiliary mapping technique of Section~\ref{sec:auxmap} with the PIELM framework of Section~\ref{sec:background} to propose the SF-ELM method, and extend it to domains with several singular corners.

\subsection{Singularity-frozen extreme learning machine}\label{sec:map}
In \cite{BabuskaOh1990MAM,LucasOh1993MAM}, the mapping \eqref{eq:mapphi} is applied to the elements around the corner in the finite element method. Here we use the auxiliary coordinates $\zeta=(\xi,\eta)$ given by the inverse mapping directly as the input coordinates of PIELM, that is, we evaluate the neurons of \eqref{eq:elm} in the mapped coordinates \eqref{eq:map}:
\begin{equation}
  \label{eq:sfelm}
  \tilde u(x) = \sum_{i=1}^{n} w_i\,\sigma\bigl(\alpha_i\cdot\zeta(x) + \beta_i\bigr).
\end{equation}
In model \eqref{eq:sfelm}, the mapping \eqref{eq:map} depends only on the opening angle $\omega$ and, like the input weights $\alpha_i$ and biases $\beta_i$, is prescribed prior to computation and not trained.

\begin{figure}[!htb]
  \centering
  \includegraphics[width=0.68\textwidth]{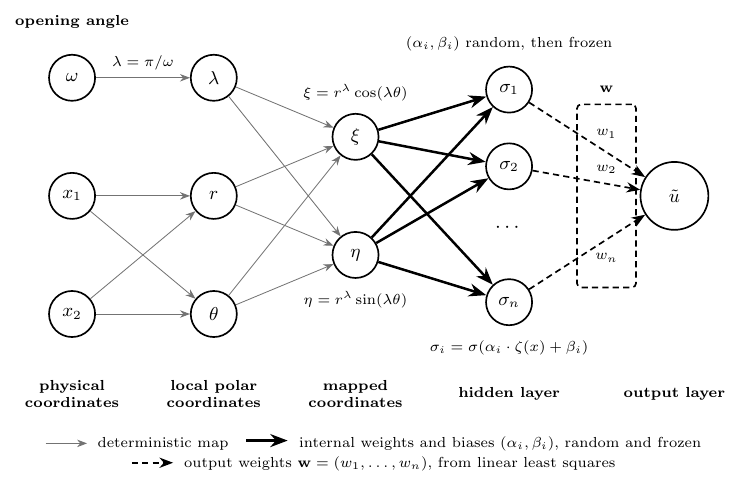}
  \caption{Architecture of SF-ELM on a domain with one re-entrant corner. The opening angle $\omega$ determines $\lambda=\pi/\omega$, and $x$ is mapped to $\zeta(x)=(\xi,\eta)$ before entering the hidden layer. The input weights $\alpha_i$ and biases $\beta_i$ are set randomly and then kept fixed, and the output weights $\mathbf{w}$ are obtained by linear least squares.}
  \label{fig:architecture}
\end{figure}

This paper focuses primarily on the singular terms with $m\lambda\notin\mathbb{Z}$ in the expansion \eqref{eq:expansion}. By \eqref{eq:Smzeta}, under the auxiliary mapping these terms become polynomials $\Ima\zeta^m$, which are analytic in $\zeta$ near the corner, so no singular functions are introduced into the approximation space explicitly. Moreover,  the constants $K_m$ in \eqref{eq:expansion} need not be found in advance, and are determined automatically together with the regular part through the output weights $\mathbf{w}$. 
Fig.~\ref{fig:architecture} shows the network architecture of SF-ELM.

By \eqref{eq:map} and the chain rule for differentiation, the Laplacian of \eqref{eq:sfelm} has the closed-form expression
\begin{equation}
  \label{eq:lap}
  \Delta\tilde u(x) = \lambda^2 r^{2\lambda-2} \sum_{i=1}^{n} w_i\,\|\alpha_i\|^2\, \sigma''\bigl(\alpha_i\cdot\zeta(x)+\beta_i\bigr), \qquad r>0.
\end{equation}
Only the output-layer coefficients $\mathbf{w}$ are determined by least squares, the factor \(\lambda^2 r^{2\lambda-2}\), which characterizes the singularity of the solution, is fixed in advance by the coordinate transformation introduced, together with the exact evaluation of the Laplacian operator, rather than learned as a trainable parameter. We therefore refer to \eqref{eq:sfelm} as the singularity-frozen extreme learning machine (SF-ELM).
Algorithm~\ref{alg:sfelm} summarizes the complete solution procedure of SF-ELM.

\begin{algorithm}[!htb]
  \caption{Singularity-frozen extreme learning machine (SF-ELM).}
  \label{alg:sfelm}
  \KwRequire{opening angle $\omega$, source term $f$ and boundary function $g$, number of neurons $n$, numbers of interior and boundary collocation points $M, M_b$, boundary weight $\tau$}
  \KwEnsure{weights $\mathbf{w}$ and the approximate solution \eqref{eq:sfelm}}
  Compute the mapping exponent $\lambda=\pi/\omega$.\;
  Generate the input weights $\alpha_i$ and biases $\beta_i$ ($i=1,\dots,n$) randomly and keep them fixed.\;
  Choose interior collocation points $x_j\in\Omega$ (excluding the singular vertex), $j=1,\dots,M$, and boundary collocation points $y_k\in\partial\Omega$, $k=1,\dots,M_b$.\;
  Compute the mapped coordinates $\zeta(x_j)$ and $\zeta(y_k)$ by \eqref{eq:map}.\;
  Assemble the matrix $\mathbb{S}$ by \eqref{eq:lap}, with entries $\mathbb{S}_{ji}=-\lambda^2r_j^{2\lambda-2}\|\alpha_i\|^2\sigma''(\alpha_i\cdot\zeta(x_j)+\beta_i)/\sqrt{M}$; assemble the boundary matrix $\mathbb{B}$ with entries $\mathbb{B}_{ki}=\tau\,\sigma(\alpha_i\cdot\zeta(y_k)+\beta_i)/\sqrt{M_b}$; and compute the right-hand side vectors $\mathbf{f}$ and $\mathbf{g}$ as defined in Section~\ref{sec:background}.\;
  Solve the linear system \eqref{eq:system} in the least-squares sense by an SVD-based method to obtain the output weights $\mathbf{w}$.\;
\end{algorithm}

\FloatBarrier
\subsection{Extension to domains with multiple corners}\label{sec:multi}
In this subsection we build on SF-ELM to propose the multi SF-ELM for singular Poisson problems with several re-entrant corners. The idea is as follows: a single mapping \eqref{eq:map} addresses only one re-entrant corner, so we construct a coordinate mapping for each re-entrant corner and assign a sub-network to it; each sub-network takes the corresponding mapped coordinates as its input, and the outputs of all sub-networks are summed linearly to form the final approximate solution.

\begin{figure}[!htb]
  \centering
  \includegraphics[width=0.66\textwidth]{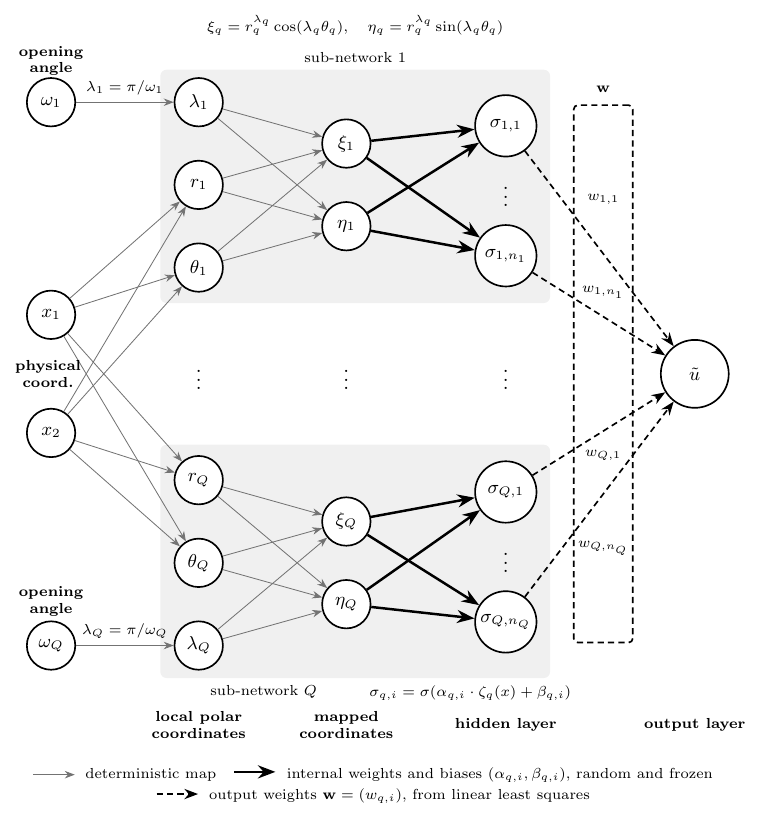}
  \caption{Architecture of the multi SF-ELM on a domain with $Q$ re-entrant corners. The opening angle $\omega_q$ determines $\lambda_q=\pi/\omega_q$, each sub-network takes the mapped coordinates $\zeta_q(x)$ of the corresponding corner as its input, and the outputs of all sub-networks are added linearly to give $\tilde u$. The input weights $\alpha_{q,i}$ and biases $\beta_{q,i}$ are set randomly and kept fixed, and the output weights $\mathbf{w}$ are obtained by linear least squares.}
  \label{fig:architecture_multi}
\end{figure}

\begin{figure}[!htb]
  \centering
  \includegraphics[width=0.75\textwidth]{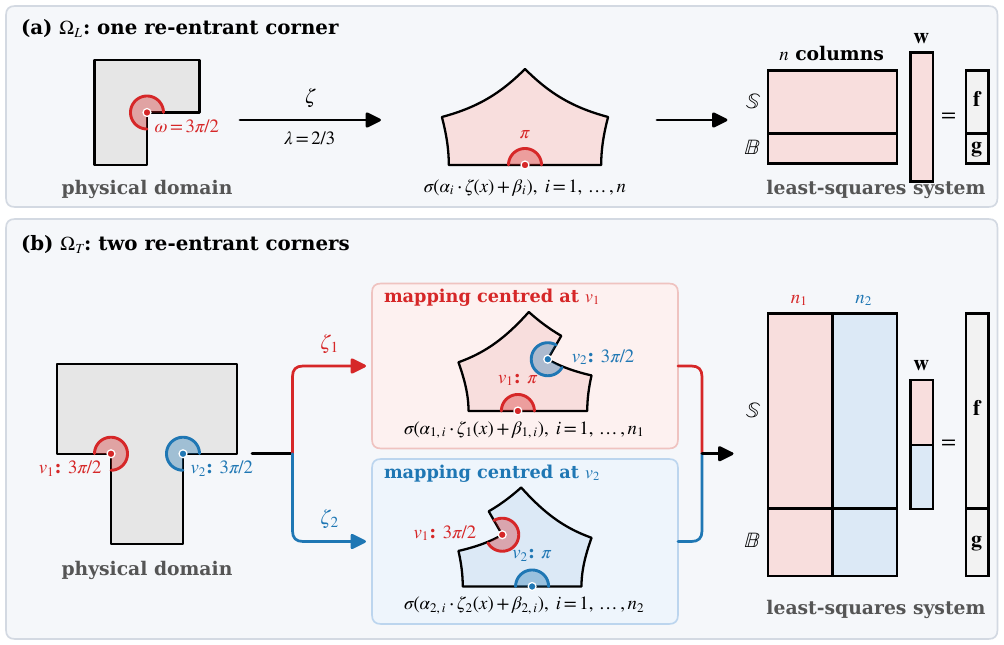}
  \caption{Coordinate mappings of SF-ELM on domains with one or two re-entrant corners, and the structure of the linear system \eqref{eq:system}. (a) L-shaped domain $\Omega_L$: the mapping $\zeta$ changes the opening angle at the re-entrant corner from $3\pi/2$ to $\pi$, and all neurons take $\zeta(x)$ as their input. (b) T-shaped domain $\Omega_T$: the mappings $\zeta_1$ and $\zeta_2$ are centered at the re-entrant corners $v_1$ and $v_2$, respectively, and both act on the physical coordinates; $\zeta_q$ changes the opening angle at $v_q$ to $\pi$ and leaves the opening angle at the other corner unchanged. The two sub-networks correspond to $n_1$ and $n_2$ columns of the coefficient matrix, and all output weights $\mathbf{w}$ are obtained simultaneously from a single linear least-squares solve.}
  \label{fig:multi_steps}
\end{figure}

Suppose that $\Omega$ has $Q$ re-entrant corners, the $q$th of which has opening angle $\omega_q$, let $\lambda_q=\pi/\omega_q$, $(r_q,\theta_q)$ be local polar coordinates at this vertex, and $\zeta_q$ be the coordinate mapping \eqref{eq:map} centered at this vertex with exponent $\lambda_q$. The multi SF-ELM approximate solution is
\begin{equation}
  \label{eq:multi}
  \tilde u(x) = \sum_{q=1}^{Q}\sum_{i=1}^{n_q} w_{q,i}\, \sigma\bigl(\alpha_{q,i}\cdot\zeta_q(x)+\beta_{q,i}\bigr),
\end{equation}
where $n_q$ is the number of neurons of the $q$th sub-network, taken as $n_q\approx n/Q$ with $\sum_{q=1}^{Q}n_q=n$ so that the total number of neurons is unchanged. Fig.~\ref{fig:architecture_multi} shows its architecture. Fig.~\ref{fig:multi_steps} illustrates the treatment of two re-entrant corners on the T-shaped domain and compares it with the single-corner case. The Laplacian of each sub-network is given by \eqref{eq:lap} with the local radius $r_q$, and all output weights are still obtained jointly from a linear least-squares problem. Algorithm~\ref{alg:multi} summarizes the solution steps of the multi SF-ELM.

\begin{algorithm}[!htb]
  \caption{Multi SF-ELM.}
  \label{alg:multi}
  \KwRequire{number of re-entrant corners $Q$, corner coordinates and opening angles $\omega_q$, source term $f$ and boundary function $g$, total number of neurons $n$, numbers of interior and boundary collocation points $M, M_b$, boundary weight $\tau$}
  \KwEnsure{weights $\mathbf{w}$ and the approximate solution \eqref{eq:multi}}
  For $q=1,\dots,Q$, compute $\lambda_q=\pi/\omega_q$, and assign sub-network widths $n_q\approx n/Q$ such that $\sum_{q=1}^{Q}n_q=n$.\;
  For $q=1,\dots,Q$ and $i=1,\dots,n_q$, generate the input weights $\alpha_{q,i}$ and biases $\beta_{q,i}$ randomly and keep them fixed.\;
  Choose interior collocation points $x_j\in\Omega$ (excluding all singular vertices), $j=1,\dots,M$, and boundary collocation points $y_k\in\partial\Omega$, $k=1,\dots,M_b$.\;
  For $q=1,\dots,Q$, compute the local mapped coordinates $\zeta_q(x_j)$ and $\zeta_q(y_k)$ by \eqref{eq:map}.\;
  Assemble the matrix $\mathbb{S}$ by \eqref{eq:lap} with the local radius $r_q$; its entry in row $j$ and the column of neuron $(q,i)$ is $-\lambda_q^2r_q(x_j)^{2\lambda_q-2}\|\alpha_{q,i}\|^2\sigma''(\alpha_{q,i}\cdot\zeta_q(x_j)+\beta_{q,i})/\sqrt{M}$; assemble the matrix $\mathbb{B}$, whose entry in row $k$ and the column of neuron $(q,i)$ is $\tau\,\sigma(\alpha_{q,i}\cdot\zeta_q(y_k)+\beta_{q,i})/\sqrt{M_b}$; and compute the vectors $\mathbf{f}$ and $\mathbf{g}$ as defined in Section~\ref{sec:background}.\;
  Solve the linear system \eqref{eq:system} in the least-squares sense by an SVD-based method to obtain the output weights $\mathbf{w}=(w_{q,i})$.\;
\end{algorithm}

\section{Numerical experiments}\label{sec:numerics}
In this section, we take Poisson equations and a semilinear equation on several domains as examples to illustrate the numerical efficiency of the proposed SF-ELM, and compare the results with those of PIELM and SEPINN. All numerical experiments are run on a CPU in double precision, and the three algorithms are implemented in PyTorch 2.13.

In all experiments, $\tanh$ is used as the activation function of all neural networks. The training set consists of interior and boundary collocation points: the interior points are sampled uniformly at random in the domain, with no points within a distance $10^{-4}$ of the re-entrant vertex or crack tip, the boundary points are distributed among the edges in proportion to their lengths, each edge is divided into equal subintervals, and one point is taken at random in each subinterval. The test set consists of $10^4$ interior points, sampled in the same way as the interior collocation points. SEPINN is first trained with the Adam optimizer for $600$ iterations and then with the L-BFGS optimizer. The output weights of PIELM and SF-ELM are obtained by solving a linear least-squares problem with an SVD-based method, for the semilinear equation, both methods use the Gauss--Newton iteration, with one linear least-squares problem per step. The input weights and biases of PIELM and SF-ELM are drawn uniformly at random from $[-3,3]^2$ and $[-3,3]$, respectively, and the boundary weight is $\tau=10$.

\begin{figure}[!htb]
  \centering
  \includegraphics[width=0.75\textwidth]{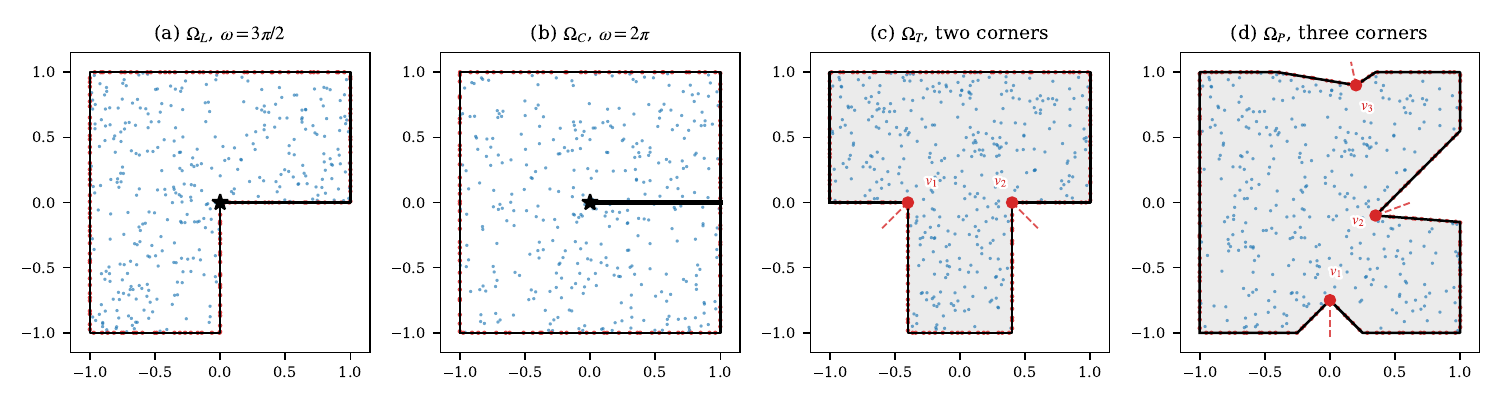}
  \caption{The domains and some of the collocation points (blue: interior; red: boundary). Stars and red dots mark the re-entrant vertices or crack tips.}
  \label{fig:domains}
\end{figure}

\begin{figure}[!htbp]
  \centering
  \includegraphics[width=0.8\textwidth]{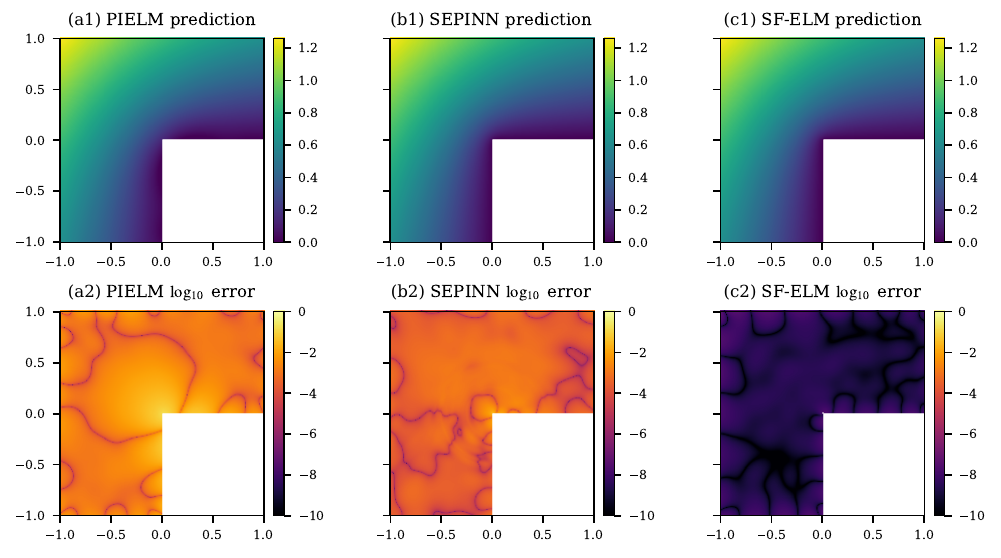}
  \caption{Example~\ref{sec:L1} (seed 1): (a1)--(c1) the predictions of PIELM, SEPINN, and SF-ELM; (a2)--(c2) the pointwise errors on a common logarithmic color scale.}
  \label{fig:L1}
\end{figure}

\exhead\label{sec:L1}We consider the two-dimensional Poisson equation in the domain $\Omega_L=(-1,1)^2\setminus([0,1]\times[-1,0])$,
\begin{equation}
  \label{eq:L1}
  \left\{
  \begin{aligned}
    -\Delta u &= f && \text{in }\Omega_L,\\
    u &= g && \text{on }\partial\Omega_L,
  \end{aligned}
  \right.
\end{equation}
with the exact solution $u=S_1=r^{2/3}\sin(2\theta/3)$, the source term $f=0$, and the boundary function $g$ given by the exact solution. In this example, the number of neurons is $n=200$, the architecture of the neural network in SEPINN is $2$-$20$-$20$-$20$-$1$, and the learning rates of the two stages are $10^{-3}$ (Adam) and $0.05$ (L-BFGS). The training set consists of $3000$ interior and $800$ boundary collocation points, and the test set consists of $10^4$ interior points. The performance of SEPINN, PIELM, and SF-ELM is summarized in Table~\ref{tab:L1}, and the predicted solutions and pointwise errors are shown in Fig.~\ref{fig:L1}. The relative $\ell_2$ errors of PIELM and SEPINN are about $1.5\times10^{-2}$ and $1.5\times10^{-3}$, respectively, whereas that of SF-ELM is about $5.4\times10^{-10}$, the smallest. This shows that PIELM, unlike the other two methods, is ineffective in approximating the solution of this singular problem.

\begin{table}[!htb]
  \caption{Example~\ref{sec:L1}: relative $\ell_2$ errors over ten seeds.}
  \label{tab:L1}
  \centering\small
  \begin{tabular}{llll}
    \toprule
    Method & Unknowns & Relative $\ell_2$ error & [min, max] \\
    \midrule
    PIELM & $200$ & $1.5\times10^{-2}$ & [$1.4\times10^{-2}$, $1.8\times10^{-2}$] \\
    SEPINN & $922$ & $1.5\times10^{-3}$ & [$1.1\times10^{-3}$, $2.0\times10^{-3}$] \\
    SF-ELM & $200$ & $5.4\times10^{-10}$ & [$5.3\times10^{-11}$, $6.9\times10^{-9}$] \\
    \bottomrule
  \end{tabular}
\end{table}

\begin{figure}[!htbp]
  \centering
  \includegraphics[width=0.8\textwidth]{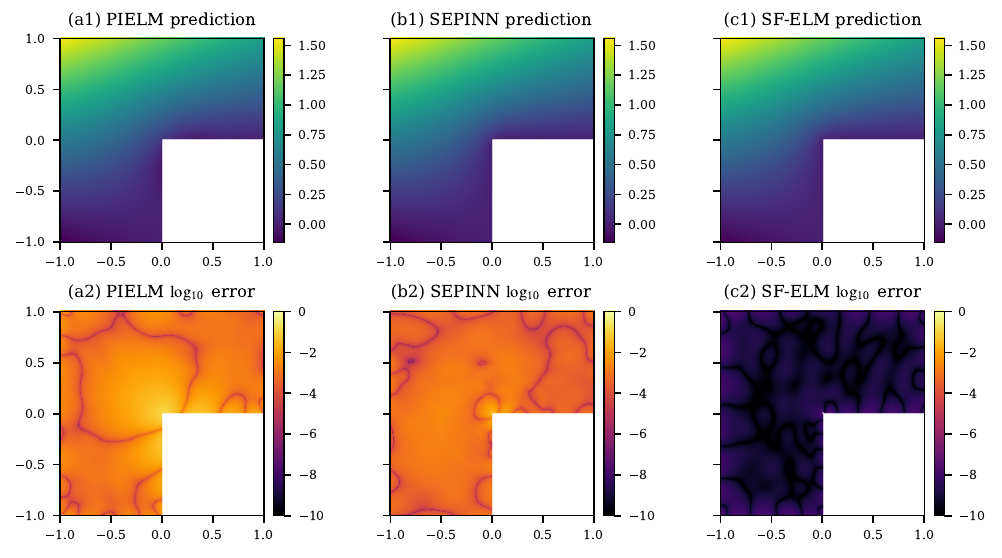}
  \caption{Example~\ref{sec:L2} (seed 1): (a1)--(c1) the predictions of PIELM, SEPINN, and SF-ELM; (a2)--(c2) the pointwise errors on a common logarithmic color scale.}
  \label{fig:L2}
\end{figure}

\exhead\label{sec:L2}We consider the two-dimensional Poisson equation \eqref{eq:L1} in the domain $\Omega_L$ with the exact solution $u=S_1+0.35\,S_2-0.15\,S_3$, the source term $f=0$, and the boundary function $g$ given by the exact solution. In this example, the number of neurons, the architecture and learning rates of SEPINN, and the training and test sets are the same as in Example~\ref{sec:L1}. The performance of SEPINN, PIELM, and SF-ELM is summarized in Table~\ref{tab:L2}, and the predicted solutions and pointwise errors are shown in Fig.~\ref{fig:L2}. The relative $\ell_2$ errors of PIELM and SEPINN are about $1.4\times10^{-2}$ and $2.3\times10^{-3}$, respectively, whereas that of SF-ELM is about $4.3\times10^{-9}$, the smallest. The numerical results of this example show that SF-ELM is more accurate than both PIELM and SEPINN.

\begin{table}[!htb]
  \caption{Example~\ref{sec:L2}: relative $\ell_2$ errors over ten seeds.}
  \label{tab:L2}
  \centering\small
  \begin{tabular}{llll}
    \toprule
    Method & Unknowns & Relative $\ell_2$ error & [min, max] \\
    \midrule
    PIELM & $200$ & $1.4\times10^{-2}$ & [$1.4\times10^{-2}$, $1.5\times10^{-2}$] \\
    SEPINN & $922$ & $2.3\times10^{-3}$ & [$1.7\times10^{-3}$, $3.7\times10^{-3}$] \\
    SF-ELM & $200$ & $4.3\times10^{-9}$ & [$5.4\times10^{-10}$, $2.5\times10^{-8}$] \\
    \bottomrule
  \end{tabular}
\end{table}

\begin{figure}[!htbp]
  \centering
  \includegraphics[width=0.8\textwidth]{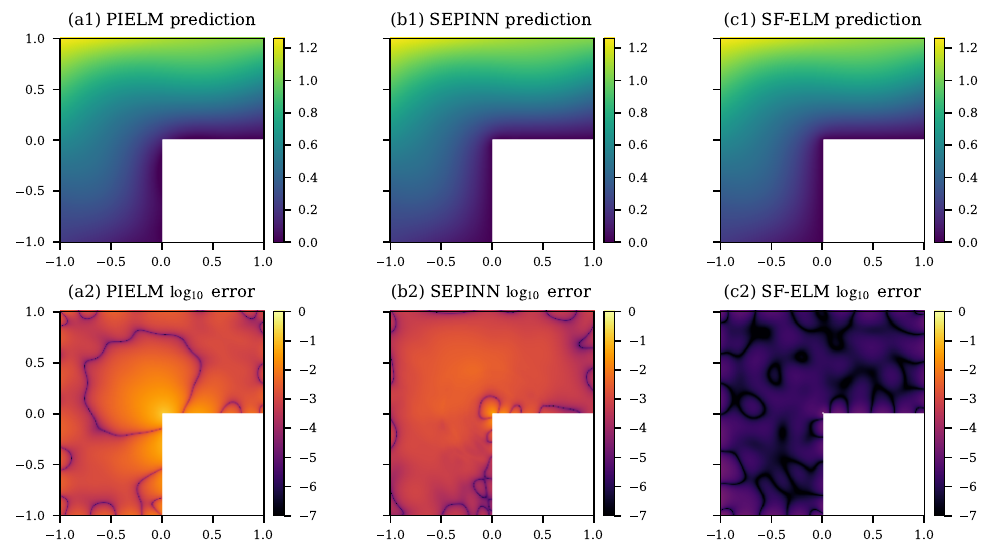}
  \caption{Example~\ref{sec:L3} (seed 1): (a1)--(c1) the predictions of PIELM, SEPINN, and SF-ELM; (a2)--(c2) the pointwise errors on a common logarithmic color scale.}
  \label{fig:L3}
\end{figure}

\exhead\label{sec:L3}We consider the two-dimensional Poisson equation \eqref{eq:L1} in the domain $\Omega_L$ with the exact solution $u=S_1+0.3\,S_2+0.1\sin(\pi x_1)\sin(\pi x_2)$, the source term $f=0.2\pi^2\sin(\pi x_1)\sin(\pi x_2)$, and the boundary function $g$ given by the exact solution. In this example, the number of neurons, the architecture and learning rates of SEPINN, and the training and test sets are the same as in Example~\ref{sec:L1}. The performance of the three algorithms is summarized in Table~\ref{tab:L3}, and the predicted solutions and pointwise errors are shown in Fig.~\ref{fig:L3}. The relative $\ell_2$ errors of PIELM and SEPINN are about $1.5\times10^{-2}$ and $2.6\times10^{-3}$, respectively, whereas that of SF-ELM is about $5.8\times10^{-6}$, the smallest.

\begin{table}[!htb]
  \caption{Example~\ref{sec:L3}: relative $\ell_2$ errors over ten seeds.}
  \label{tab:L3}
  \centering\small
  \begin{tabular}{llll}
    \toprule
    Method & Unknowns & Relative $\ell_2$ error & [min, max] \\
    \midrule
    PIELM & $200$ & $1.5\times10^{-2}$ & [$1.4\times10^{-2}$, $1.6\times10^{-2}$] \\
    SEPINN & $922$ & $2.6\times10^{-3}$ & [$2.1\times10^{-3}$, $4.7\times10^{-3}$] \\
    SF-ELM & $200$ & $5.8\times10^{-6}$ & [$3.5\times10^{-6}$, $8.0\times10^{-6}$] \\
    \bottomrule
  \end{tabular}
\end{table}

\begin{figure}[!htbp]
  \centering
  \includegraphics[width=0.8\textwidth]{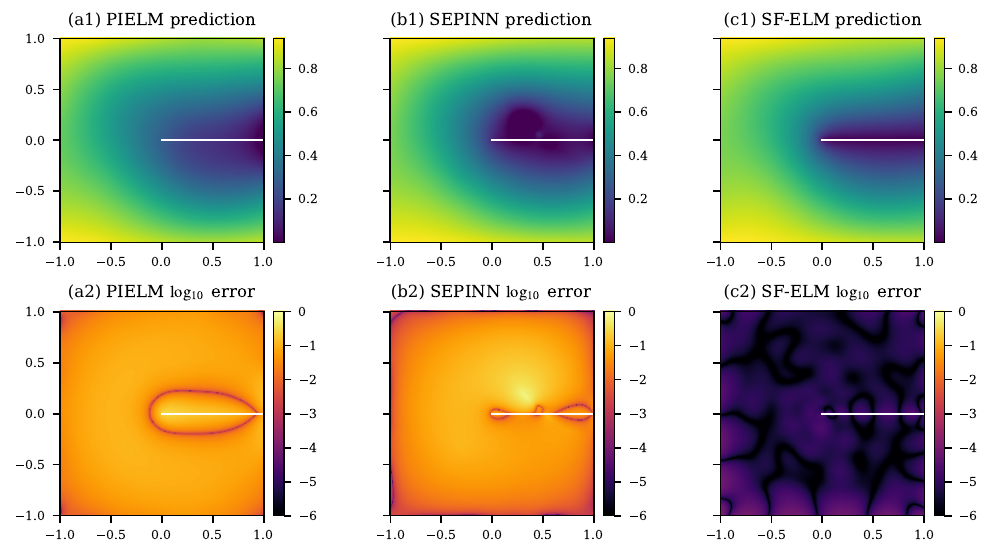}
  \caption{Example~\ref{sec:C1} (seed 1): (a1)--(c1) the predictions of PIELM, SEPINN, and SF-ELM; (a2)--(c2) the pointwise errors on a common logarithmic color scale.}
  \label{fig:C1}
\end{figure}

\begin{figure}[!htbp]
  \centering
  \includegraphics[width=0.8\textwidth]{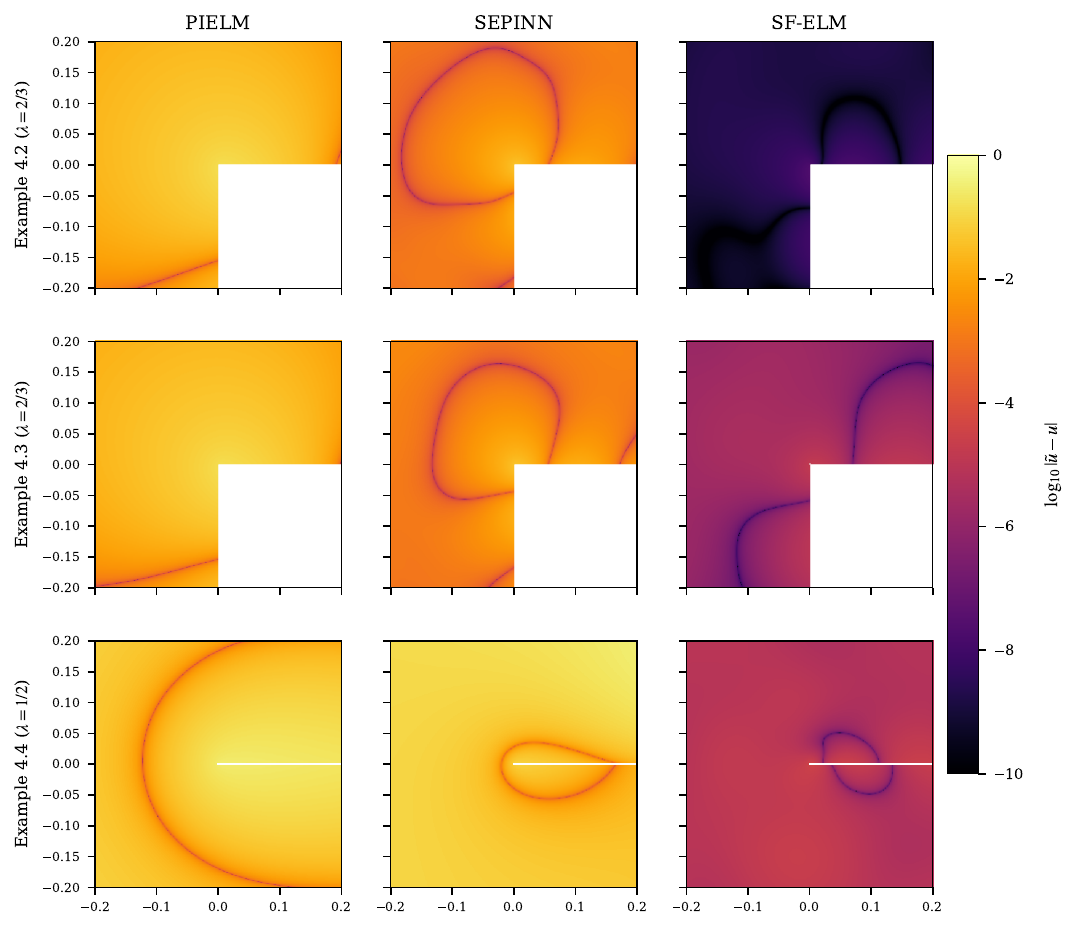}
  \caption{Pointwise errors of Examples~\ref{sec:L2}, \ref{sec:L3}, and \ref{sec:C1} in $[-0.2,0.2]^2$ around the corner (seed 1; $n=200$ for PIELM and SF-ELM), on a common color scale.}
  \label{fig:corner}
\end{figure}

\exhead\label{sec:C1}We consider the two-dimensional Poisson equation \eqref{eq:poisson} in the domain $\Omega_C=(-1,1)^2\setminus([0,1]\times\{0\})$ with the exact solution $u=S_1+0.25\,S_3+0.05\sin(\pi x_1)\sin(\pi x_2)$ ($\omega=2\pi$, $\lambda=1/2$), the source term $f=0.1\pi^2\sin(\pi x_1)\sin(\pi x_2)$, and the boundary function $g$ given by the exact solution. The solution vanishes on both faces of the crack. In this example, the number of neurons, the architecture and learning rates of SEPINN, and the training and test sets are the same as in Example~\ref{sec:L1}. The performance of the three algorithms is summarized in Table~\ref{tab:C1}, and the predicted solutions and pointwise errors are shown in Fig.~\ref{fig:C1}. The relative $\ell_2$ errors of PIELM and SEPINN are about $1.0\times10^{-1}$ and $1.7\times10^{-1}$, respectively, whereas that of SF-ELM is about $2.5\times10^{-5}$, the smallest. As the number of neurons $n$ increases from $100$ to $800$, the error of SF-ELM decreases from $8.5\times10^{-4}$ to $1.1\times10^{-8}$, whereas that of PIELM remains about $1\times10^{-1}$ (see Table~\ref{tab:C1width}). Fig.~\ref{fig:corner} shows the pointwise errors near the corner.

\begin{table}[!htb]
  \caption{Example~\ref{sec:C1}: relative $\ell_2$ errors over ten seeds.}
  \label{tab:C1}
  \centering\small
  \begin{tabular}{llll}
    \toprule
    Method & Unknowns & Relative $\ell_2$ error & [min, max] \\
    \midrule
    PIELM & $200$ & $1.0\times10^{-1}$ & [$1.0\times10^{-1}$, $1.0\times10^{-1}$] \\
    SEPINN & $922$ & $1.7\times10^{-1}$ & [$1.1\times10^{-1}$, $2.7\times10^{-1}$] \\
    SF-ELM & $200$ & $2.5\times10^{-5}$ & [$1.6\times10^{-5}$, $4.1\times10^{-5}$] \\
    \bottomrule
  \end{tabular}
\end{table}

\begin{table}[!htb]
  \caption{Example~\ref{sec:C1}: median relative $\ell_2$ errors over ten seeds for different numbers of neurons $n$.}
  \label{tab:C1width}
  \centering\small
  \begin{tabular}{lllll}
    \toprule
    Method & $n=100$ & $n=200$ & $n=400$ & $n=800$ \\
    \midrule
    PIELM & $1.0\times10^{-1}$ & $1.0\times10^{-1}$ & $1.1\times10^{-1}$ & $1.1\times10^{-1}$ \\
    SF-ELM & $8.5\times10^{-4}$ & $2.5\times10^{-5}$ & $1.9\times10^{-7}$ & $1.1\times10^{-8}$ \\
    \bottomrule
  \end{tabular}
\end{table}

\begin{figure}[!htbp]
  \centering
  \includegraphics[width=0.8\textwidth]{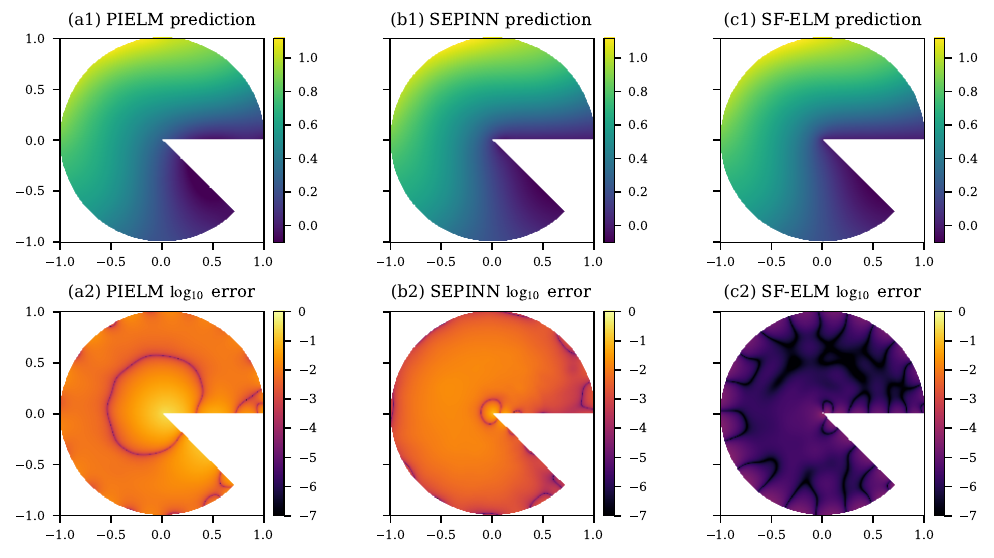}
  \caption{Example~\ref{sec:A1} (seed 1): (a1)--(c1) the predictions of PIELM, SEPINN, and SF-ELM; (a2)--(c2) the pointwise errors on a common logarithmic color scale.}
  \label{fig:A1}
\end{figure}

\exhead\label{sec:A1}We consider the two-dimensional Poisson equation \eqref{eq:poisson} in the domain $\{0<r<1,\ 0<\theta<7\pi/4\}$ with opening angle $\omega=7\pi/4$, $\lambda=4/7$, and the exact solution $u=S_1+0.3\,S_2+0.1\sin(\pi x_1)\sin(\pi x_2)$, the source term is $f=0.2\pi^2\sin(\pi x_1)\sin(\pi x_2)$, and the boundary function $g$ is given by the exact solution. In this example, the number of neurons, the architecture and learning rates of SEPINN, and the training and test sets are the same as in Example~\ref{sec:L1}. The performance of the three algorithms is summarized in Table~\ref{tab:A1}, and the predicted solutions and pointwise errors are shown in Fig.~\ref{fig:A1}. The relative $\ell_2$ errors of PIELM and SEPINN are about $4.3\times10^{-2}$ and $7.7\times10^{-3}$, respectively, whereas that of SF-ELM is about $8.1\times10^{-6}$, the smallest. The numerical results of this example show that SF-ELM is more accurate than both PIELM and SEPINN.

\begin{table}[!htb]
  \caption{Example~\ref{sec:A1}: relative $\ell_2$ errors over ten seeds.}
  \label{tab:A1}
  \centering\small
  \begin{tabular}{llll}
    \toprule
    Method & Unknowns & Relative $\ell_2$ error & [min, max] \\
    \midrule
    PIELM & $200$ & $4.3\times10^{-2}$ & [$4.1\times10^{-2}$, $4.6\times10^{-2}$] \\
    SEPINN & $922$ & $7.7\times10^{-3}$ & [$5.3\times10^{-3}$, $1.4\times10^{-2}$] \\
    SF-ELM & $200$ & $8.1\times10^{-6}$ & [$5.5\times10^{-6}$, $1.2\times10^{-5}$] \\
    \bottomrule
  \end{tabular}
\end{table}

\begin{figure}[!htbp]
  \centering
  \includegraphics[width=0.8\textwidth]{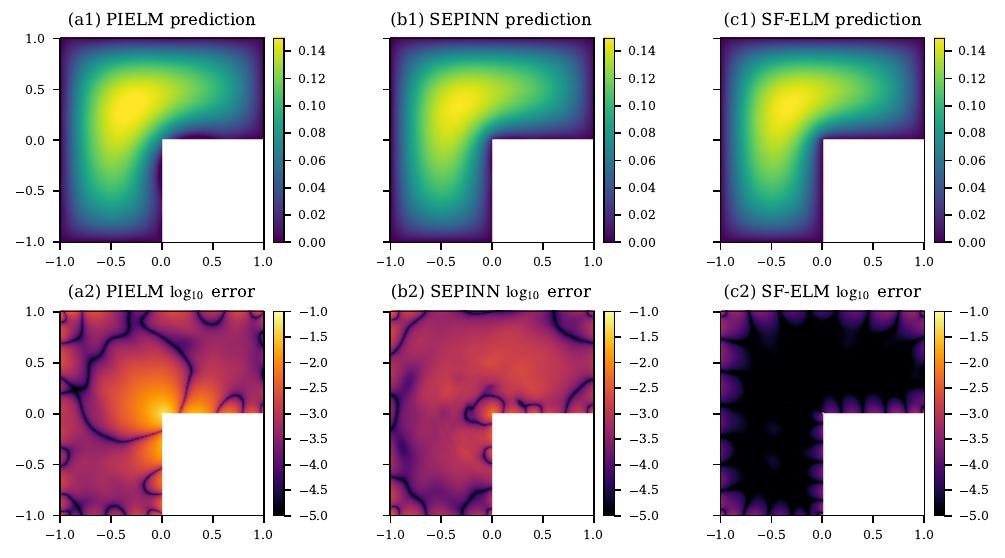}
  \caption{Example~\ref{sec:LU} (seed 1): (a1)--(c1) the predictions of PIELM, SEPINN, and SF-ELM; (a2)--(c2) the pointwise errors on a common logarithmic color scale.}
  \label{fig:LU}
\end{figure}

\exhead\label{sec:LU}We consider the two-dimensional Poisson equation \eqref{eq:L1} in the domain $\Omega_L$ with the source term $f=1$ and the homogeneous Dirichlet boundary condition $g=0$, that is, $\Delta u=-1$ in $\Omega_L$ and $u=0$ on $\partial\Omega_L$. This problem has no closed-form exact solution. The reference solution is computed by the lightning solver \cite{GopalTrefethen2019}, with a boundary error of about $10^{-12}$. In this example, the number of neurons, the architecture and learning rates of SEPINN, and the training and test sets are the same as in Example~\ref{sec:L1}. The performance of PIELM, SEPINN, and SF-ELM is summarized in Table~\ref{tab:LU}, and the predicted solutions and pointwise errors are shown in Fig.~\ref{fig:LU}. The relative $\ell_2$ errors of PIELM and SEPINN are about $4.9\times10^{-2}$ and $1.0\times10^{-2}$, respectively, whereas that of SF-ELM is about $8.4\times10^{-4}$, the smallest.

\begin{figure}[!htbp]
  \centering
  \includegraphics[width=0.56\textwidth]{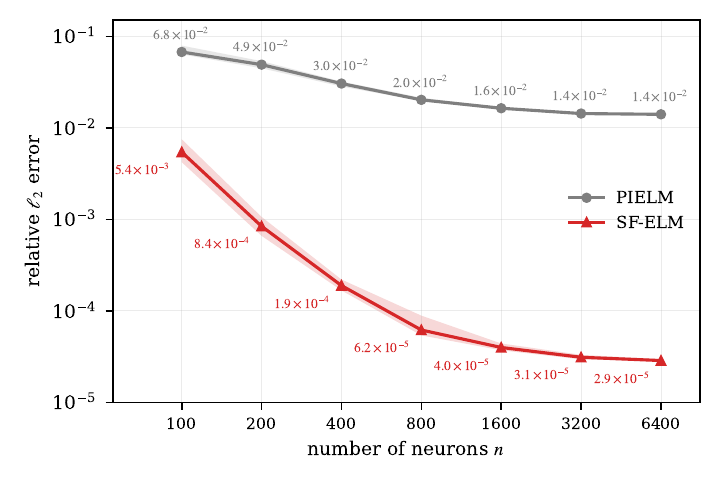}
  \caption{Example~\ref{sec:LU}: relative $\ell_2$ error against the number of neurons $n$ (markers and labels: median; bands: minimum to maximum; ten seeds, three seeds for $n=6400$).}
  \label{fig:widthLU}
\end{figure}

\begin{figure}[!htbp]
  \centering
  \includegraphics[width=0.75\textwidth]{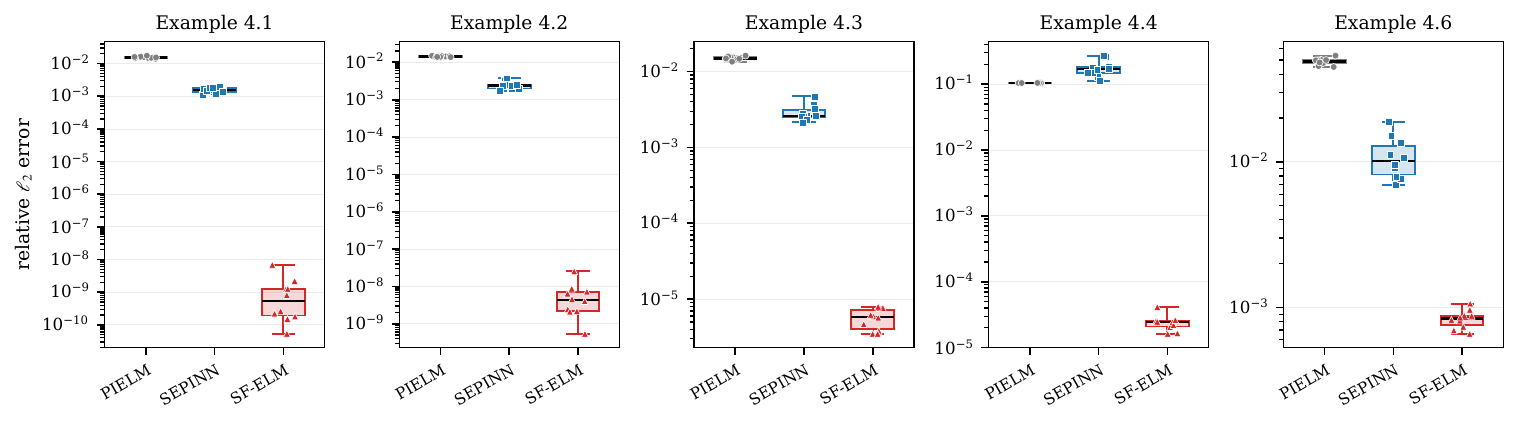}
  \caption{Relative $\ell_2$ errors over ten seeds at $n=200$ for Examples~\ref{sec:L1}, \ref{sec:L2}, \ref{sec:L3}, \ref{sec:C1}, and \ref{sec:LU} (boxes: quartiles; black lines: medians; whiskers: minimum and maximum; dots: individual seeds).}
  \label{fig:boxplot}
\end{figure}

We next study the error as the number of neurons $n$ increases. For $n=100$, $200$, $400$, and $800$ the collocation points are those above, and for $n\ge1600$ we use $4n$ interior and $n$ boundary collocation points; the test set is unchanged. Fig.~\ref{fig:widthLU} shows the median relative $\ell_2$ error of PIELM and SF-ELM over ten seeds (three seeds for $n=6400$). As $n$ increases from $100$ to $1600$, the error of SF-ELM decreases from $5.4\times10^{-3}$ to $4.0\times10^{-5}$, while that of PIELM decreases only from $6.8\times10^{-2}$ to $1.6\times10^{-2}$. For $n\ge1600$, the error of SF-ELM levels off at about $3\times10^{-5}$. The solution of this example has infinitely many singular terms and a regular part that is smooth in the physical coordinates but in general not smooth in the mapped coordinates, which limits the attainable accuracy. Fig.~\ref{fig:boxplot} shows the distribution of the errors over the ten seeds for Examples~\ref{sec:L1}--\ref{sec:C1} and for this example.

\begin{table}[!htb]
  \caption{Example~\ref{sec:LU}: relative $\ell_2$ errors over ten seeds.}
  \label{tab:LU}
  \centering\small
  \begin{tabular}{llll}
    \toprule
    Method & Unknowns & Relative $\ell_2$ error & [min, max] \\
    \midrule
    PIELM & $200$ & $4.9\times10^{-2}$ & [$4.5\times10^{-2}$, $5.4\times10^{-2}$] \\
    SEPINN & $922$ & $1.0\times10^{-2}$ & [$6.9\times10^{-3}$, $1.9\times10^{-2}$] \\
    SF-ELM & $200$ & $8.4\times10^{-4}$ & [$6.6\times10^{-4}$, $1.1\times10^{-3}$] \\
    \bottomrule
  \end{tabular}
\end{table}

\begin{figure}[!htbp]
  \centering
  \includegraphics[width=0.8\textwidth]{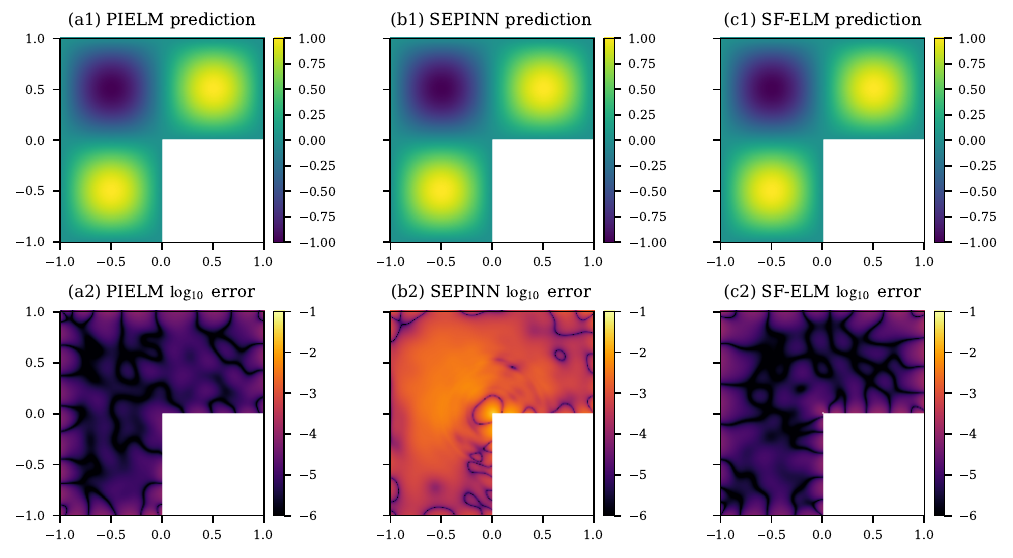}
  \caption{Example~\ref{sec:S1} (seed 1): (a1)--(c1) the predictions of PIELM, SEPINN, and SF-ELM; (a2)--(c2) the pointwise errors on a common logarithmic color scale.}
  \label{fig:S1}
\end{figure}

\exhead\label{sec:S1}We consider the two-dimensional Poisson equation \eqref{eq:L1} in the domain $\Omega_L$ with the smooth exact solution $u=\sin(\pi x_1)\sin(\pi x_2)$, the source term $f=2\pi^2\sin(\pi x_1)\sin(\pi x_2)$, and the boundary function $g$ given by the exact solution. In this example, the number of neurons, the architecture and learning rates of SEPINN, and the training and test sets are the same as in Example~\ref{sec:L1}. The performance of the three algorithms is summarized in Table~\ref{tab:S1}, and the predicted solutions and pointwise errors are shown in Fig.~\ref{fig:S1}. The relative $\ell_2$ errors of PIELM and SF-ELM are about $3.5\times10^{-5}$ and $4.2\times10^{-5}$, respectively, and that of SEPINN is about $4.3\times10^{-3}$. Here PIELM gives the smallest error, which is why we apply the mapping only at re-entrant corners.

\begin{table}[!htb]
  \caption{Example~\ref{sec:S1}: relative $\ell_2$ errors over three seeds.}
  \label{tab:S1}
  \centering\small
  \begin{tabular}{llll}
    \toprule
    Method & Unknowns & Relative $\ell_2$ error & [min, max] \\
    \midrule
    PIELM & $200$ & $3.5\times10^{-5}$ & [$2.0\times10^{-5}$, $3.6\times10^{-5}$] \\
    SEPINN & $922$ & $4.3\times10^{-3}$ & [$3.4\times10^{-3}$, $5.2\times10^{-3}$] \\
    SF-ELM & $200$ & $4.2\times10^{-5}$ & [$4.0\times10^{-5}$, $8.9\times10^{-5}$] \\
    \bottomrule
  \end{tabular}
\end{table}

\begin{figure}[!htbp]
  \centering
  \includegraphics[width=0.7\textwidth]{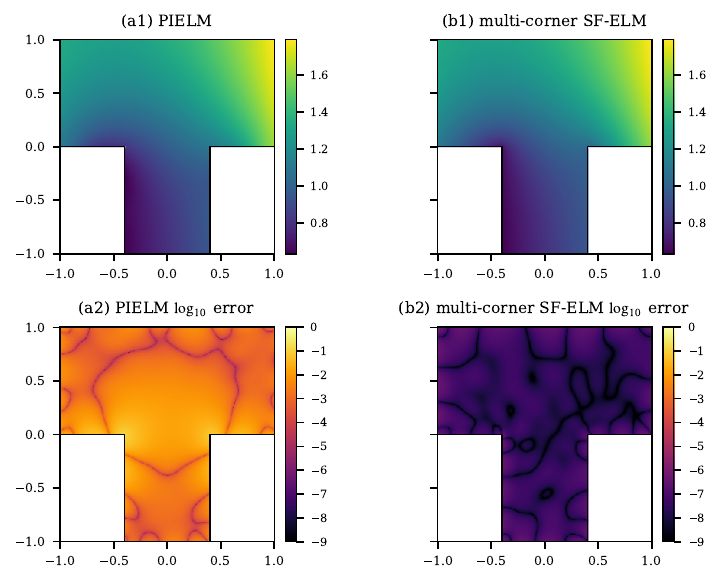}
  \caption{Example~\ref{sec:T1} (seed 1, $n=200$): (a1)--(b1) the predictions of PIELM and the multi SF-ELM; (a2)--(b2) the pointwise errors on a common logarithmic color scale.}
  \label{fig:T1}
\end{figure}

\exhead\label{sec:T1}We consider the two-dimensional Poisson equation \eqref{eq:poisson} in the T-shaped domain $\Omega_T$ (see Fig.~\ref{fig:domains}), whose re-entrant corners $v_1=(-0.4,0)$ and $v_2=(0.4,0)$ have opening angle $3\pi/2$, with the exact solution $u=S_1^{(1)}+0.4\,S_2^{(1)}+0.7\,S_1^{(2)}-0.25\,S_2^{(2)}$, where $S_m^{(q)}$ is the function $S_m$ at corner $q$, the source term is $f=0$, and the boundary function $g$ is given by the exact solution. In this example, the numbers of neurons are $n=100$, $200$, and $400$, and the training and test sets are the same as in Example~\ref{sec:L1}. The performance of PIELM and the multi SF-ELM is summarized in Table~\ref{tab:T1}, and the predicted solutions and pointwise errors for $n=200$ are shown in Fig.~\ref{fig:T1}. For $n=200$, the relative $\ell_2$ error of PIELM is about $9.8\times10^{-3}$, whereas that of the multi SF-ELM is about $3.7\times10^{-8}$.

\begin{table}[!htb]
  \caption{Example~\ref{sec:T1}: median relative $\ell_2$ errors over three seeds.}
  \label{tab:T1}
  \centering\small
  \begin{tabular}{llll}
    \toprule
    Method & $n=100$ & $n=200$ & $n=400$ \\
    \midrule
    PIELM & $1.4\times10^{-2}$ & $9.8\times10^{-3}$ & $6.6\times10^{-3}$ \\
    SF-ELM & $3.2\times10^{-5}$ & $3.7\times10^{-8}$ & $1.1\times10^{-11}$ \\
    \bottomrule
  \end{tabular}
\end{table}

\begin{figure}[!htbp]
  \centering
  \includegraphics[width=0.7\textwidth]{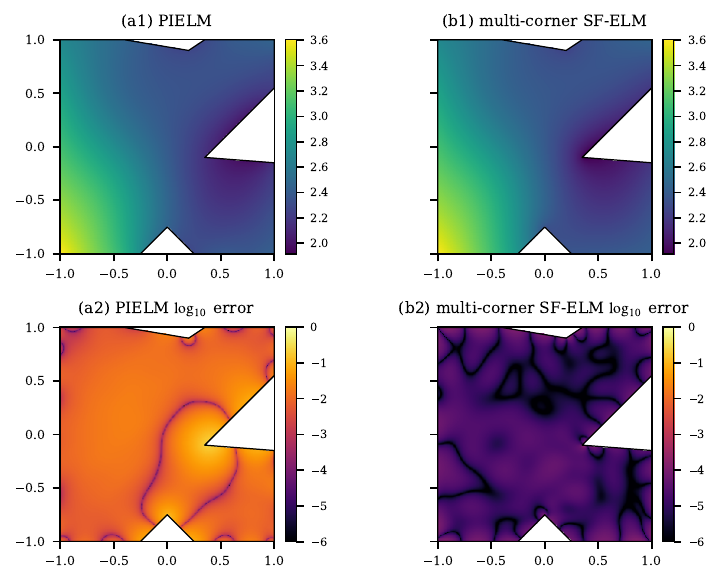}
  \caption{Example~\ref{sec:P1} (seed 1, $n=200$): (a1)--(b1) the predictions of PIELM and the multi SF-ELM; (a2)--(b2) the pointwise errors on a common logarithmic color scale.}
  \label{fig:P1}
\end{figure}

\exhead\label{sec:P1}We consider the two-dimensional Poisson equation \eqref{eq:poisson} in the irregular polygonal domain $\Omega_P$ (see Fig.~\ref{fig:domains}), which has three re-entrant corners with opening angles $\omega/\pi\approx1.500$, $1.726$, and $1.240$, with the exact solution $u=\sum_{q=1}^{3}(S_1^{(q)}+c^{(q)}S_2^{(q)})+0.1\sin(\pi x_1)\sin(\pi x_2)$, where $(c^{(q)})=(0.30,0.25,0.20)$, the source term is $f=0.2\pi^2\sin(\pi x_1)\sin(\pi x_2)$, and the boundary function $g$ is given by the exact solution. In this example, the numbers of neurons, the training and test sets, and the methods are the same as in Example~\ref{sec:T1}. The performance is summarized in Table~\ref{tab:P1}, and the predicted solutions and pointwise errors for $n=200$ are shown in Fig.~\ref{fig:P1}. For $n=200$, the relative $\ell_2$ error of PIELM is about $8.8\times10^{-3}$, whereas that of the multi SF-ELM is about $1.0\times10^{-5}$.

\begin{table}[!htb]
  \caption{Example~\ref{sec:P1}: median relative $\ell_2$ errors over three seeds.}
  \label{tab:P1}
  \centering\small
  \begin{tabular}{llll}
    \toprule
    Method & $n=100$ & $n=200$ & $n=400$ \\
    \midrule
    PIELM & $1.1\times10^{-2}$ & $8.8\times10^{-3}$ & $7.1\times10^{-3}$ \\
    SF-ELM & $3.7\times10^{-4}$ & $1.0\times10^{-5}$ & $5.1\times10^{-8}$ \\
    \bottomrule
  \end{tabular}
\end{table}

\exhead\label{sec:NL}We consider the two-dimensional semilinear equation in the domain $\Omega_L$,
\begin{equation}
  \label{eq:semilinear}
  -\Delta u+u^3=f \quad\text{in }\Omega_L, \qquad u=g \quad\text{on }\partial\Omega_L,
\end{equation}
with the same exact solution as in Example~\ref{sec:L3}, the source term $f=0.2\pi^2\sin(\pi x_1)\sin(\pi x_2)+u^3$, and the boundary function $g$ given by the exact solution. In this example, the number of neurons, the architecture and learning rates of SEPINN, and the training and test sets are the same as in Example~\ref{sec:L1}. The output weights of PIELM and SF-ELM are obtained by at most $30$ Gauss--Newton iterations. The performance of the three algorithms is summarized in Table~\ref{tab:NL}. The relative $\ell_2$ errors of PIELM and SEPINN are about $1.5\times10^{-2}$ and $2.7\times10^{-3}$, respectively, whereas that of SF-ELM is about $3.7\times10^{-6}$, the smallest of the three, and SF-ELM needs only $3$ Gauss--Newton steps.

\begin{table}[H]
  \caption{Example~\ref{sec:NL}: relative $\ell_2$ errors over three seeds and numbers of Gauss--Newton steps.}
  \label{tab:NL}
  \centering\small
  \begin{tabular}{lllll}
    \toprule
    Method & Unknowns & Relative $\ell_2$ error & [min, max] & Gauss--Newton steps \\
    \midrule
    PIELM & $200$ & $1.5\times10^{-2}$ & [$1.5\times10^{-2}$, $1.5\times10^{-2}$] & $30$ \\
    SEPINN & $922$ & $2.7\times10^{-3}$ & [$1.9\times10^{-3}$, $4.8\times10^{-3}$] & -- \\
    SF-ELM & $200$ & $3.7\times10^{-6}$ & [$2.7\times10^{-6}$, $4.5\times10^{-6}$] & $3$ \\
    \bottomrule
  \end{tabular}
\end{table}

\section{Conclusions}\label{sec:conclusions}
In this paper, we have proposed SF-ELM for the Poisson equation with corner singularities. The key idea is to evaluate each neuron at the mapped coordinate \(\zeta(x)\) supplied by the auxiliary mapping. Based on the mapping, the Laplacian admits a closed-form expression, so the output weights follow from a least-squares solve. No enrichment of the approximation space with singular functions is required, and each corner is handled by its own sub-network of neurons. The numerical experiments show that, on the singular problems considered here, SF-ELM reduces the relative \(\ell_2\) error of the standard PIELM by about two to seven orders of magnitude.

\section*{Code availability}
The code will be made publicly available at \url{https://github.com/suisui090705-hue/SF-ELM} upon acceptance of the paper.

\section*{Acknowledgments}
This research was partially supported by National Key Research and Development Program of China (No. 2024YFA1012600), NSFC Project (12431014) and the Postgraduate Scientific Research Innovation Project of Xiangtan University (XDCX2026Y314), and Scientific Research Program Funded by Shaanxi Provincial Education Department (Program No.22JK0300).


\end{document}